\documentclass[pdflatex,Numbered]{sn-jnl}

\usepackage{graphicx}%
\usepackage{multirow}%
\usepackage{amsmath,amssymb,amsfonts}%
\usepackage{amsthm}%
\usepackage{mathrsfs}%
\usepackage{xcolor}%
\usepackage{textcomp}%
\usepackage{manyfoot}%
\usepackage{booktabs}%
\usepackage{algorithm}%
\usepackage{algorithmicx}%
\usepackage{algpseudocode}%
\usepackage{listings}%

\usepackage[numbers,sort&compress]{natbib}

\usepackage{array}
\usepackage{bbm}
\usepackage{scalerel}
\usepackage{stackengine,wasysym}
\usepackage{cancel}
\usepackage{xfrac}
\usepackage{float}
\usepackage{empheq}
\usepackage[titles]{tocloft}

\newtheorem{theorem}{Theorem}
\newtheorem{remark}{Remark}%

\let\oldquote\quote
\let\endoldquote\endquote
\renewenvironment{quote}[2][]
  {\if\relax\detokenize{#1}\relax
     \def\quoteauthor{#2}%
   \else
     \def\quoteauthor{#2~---~#1}%
   \fi
   \oldquote}
  {\par\nobreak\smallskip\hfill(\quoteauthor)%
\endoldquote\addvspace{\bigskipamount}}

\hypersetup{
}

\newcommand{\R}{\mathbbm{R}}
\newcommand{\bcdot}{\ensuremath{\boldsymbol{\cdot}}}

\newcommand{\tr}{{\scriptscriptstyle \rm T}}

\newcommand{\CQFD}{\begin{flushright}     $\square$ \end{flushright}}

\DeclareMathOperator*{\esssup}{ess\,sup}

\begin{document}

\newtheorem{lemma}[theorem]{Lemma}
\newtheorem{prop}[theorem]{Proposition}
\newtheorem{hyp}[theorem]{Hypothesis}

\newtheorem{acknowledgement}[theorem]{Acknowledgement}
\newtheorem{axiom}[theorem]{Axiom}
\newtheorem{case}[theorem]{Case}
\newtheorem{claim}[theorem]{Claim}
\newtheorem{conclusion}[theorem]{Conclusion}
\newtheorem{condition}[theorem]{Condition}
\newtheorem{conjecture}[theorem]{Conjecture}
\newtheorem{corollary}[theorem]{Corollary}
\newtheorem{criterion}[theorem]{Criterion}
\newtheorem{exercise}[theorem]{Exercise}
\newtheorem{notation}[theorem]{Notation}
\newtheorem{problem}[theorem]{Problem}
\newtheorem{solution}[theorem]{solution}
\newtheorem{summary}[theorem]{Summary}

\numberwithin{theorem}{section}

\title{Elliptic regularity of an anisotropic Stokes operator on cylindrical domains with ``uncurved free-slip'' boundary conditions}




\author*[1]{\fnm{Antoine} \sur{Moneyron}}\email{antoine.moneyron@inria.fr}


\affil[1]{\orgname{Univ Rennes, INRIA, IRMAR UMR 6625}, \orgaddress{\city{Rennes}, \country{France}}}


\abstract{We give a proof of an elliptic regularity result for a Stokes operator defined on cylindrical domains (as in Guill\'{e}n-Gonz\'{a}lez et al., 2001), and associated to what we call ``uncurved free-slip'' type boundary conditions (as in Cao and Titi, 2007). This ensures the uniqueness of strong solutions to the primitive equations, as studied in the latter article.}




\maketitle

\textbf{Acknowledgements.} The author thanks David Lannes for his sharp questions on this topic, as they revealed the need for a proof in this specific context. The author also addresses his thanks to Monique Dauge and Dominic Breit for their insightful answers and comments on the matter. Finally, the author thanks his PhD advisors Arnaud Debussche and \'{E}tienne M\'{e}min. He is especially grateful to Arnaud Debussche for his careful reading of the manuscript, in particular of the proofs, and for many fruitful discussions which led to significant improvements.

\section{Introduction}\label{sec1}

Ocean flow modelling is a vast and evolving research domain. More particularly, the primitive equations are widely used to model geophysical flows \cite{Vallis2006}. Although these equations date back to Richardson \cite{Richardson2007}, who derived them from the 3D Navier-Stokes equations, building on the work of Bjerknes \cite{bjerknes1904}, the suitable mathematical framework was only introduced much later, in the seminal article \cite{JTW1992}. The global-in-time well-posedness of these equations remained an open question for long, until the milestone work \cite{CT_2007}, where the existence of strong solutions under appropriate boundary conditions is proven. Notably, the proof relies on the decomposition of the velocity into two modes: the barotropic one (the vertical average) and the baroclinic one (the deviation to this average), which follow different dynamics. Respectively, these are 2D Navier-Stokes and 3D viscous Burgers dynamics, up to some (non-linear) coupling terms. Other proofs have been proposed for related systems, for example \cite{Kukavica2007} with the boundary conditions of \cite{GMR_2001}, and \cite{Kobelkov2006} where an evolution equation on the density is also present.

However, the uniqueness of the strong solutions usually follows from on the elliptic regularity of the Stokes operator associated to the primitive equations, as shown in \cite{GMR_2001}. Despite these operators being defined similarly \emph{inside} the bounded domain, they are associated to different boundary conditions in \cite{CT_2007} and \cite{GMR_2001}. As a matter of fact, the conditions used in \cite{CT_2007} can be interpreted as what we call ``uncurved free-slip'' boundary conditions, while a combination of Neumann and Dirichlet ones is considered in \cite{GMR_2001}. These operators will be defined precisely below.

For this reason, it is not immediate that the elements of the domain $\mathcal{D}(A)$ have $H^2$ regularity, where we denote by $A$ the Stokes operator to be defined below. This inclusion is typically needed for the proofs of uniqueness of strong solutions, using the Sobolev embedding $H^2 \hookrightarrow L^\infty$ in dimension three. Beyond the deterministic setting, many works have studied these equations in the stochastic context \cite{DGHT_2011, DGHTZ_2012, BS_2021, AHHS_2022, DMM2026}. In particular, \cite{DMM2026} uses the boundary conditions of \cite{CT_2007}, and therefore faces the same issue concerning the proof of uniqueness.

Many articles exist in the literature concerning the regularity of Stokes and/or diffusion operators. For example, \cite{Ziane1995_applicable, Ziane1995_climatology} treat diffusion and Stokes problems on cylindrical domains with non-flat bottom, and with various boundary conditions (Dirichlet and/or Neumann, homogeneous and/or inhomogeneous). Similar systems involving Robin boundary conditions are covered in \cite{HTZ2002}. In particular, \cite{GMR_2001} uses the results of \cite{Ziane1995_applicable} to study a Stokes problem with the same interior operator as that of \cite{CT_2007}. The simpler case of horizontally periodic boundary conditions has also been treated (also known as \emph{water world} or \emph{aqua planet}), both in the deterministic \cite{HHK2016} and in the stochastic setting \cite{AHHS_2022}.

To the best of our knowledge, no proof of elliptic regularity with the boundary conditions of \cite{CT_2007} exists in the literature in the context of cylindrical domains. The aim of this article is to bridge this gap by providing a proof in such case. The boundary conditions we consider are those of \cite{CT_2007} in the homogeneous case, and read as follows for the velocity, see \eqref{boundary-conditions}: Neumann on the top and bottom, and ``Dirichlet for the normal component, Neumann for the tangential component'' on the lateral boundary. For the tracers, it reads as: Neumann everywhere for the salinity, Robin on the top and Neumann elsewhere for the temperature. Due to a commutation term, the curvature $\kappa$, defined such that $\partial_{\bold{t}_H} \bold{n}_H = \kappa \bold{t}_H$, may appear in the expression of the boundary condition, depending on the chosen formalism. In turn, the boundary conditions we consider can be interpreted as the more classical free-slip boundary condition, where the curvature effects have been neglected. For this reason, we call them ``uncurved free-slip''. In fact, the ``true'' free-slip condition does not yield any particular difficulty and the result follows \emph{mutatis mutandis} from the proof we give below, see in particular \eqref{eq-pbm-phi} and \eqref{eq-pbm-u''}. Establishing a similar result in the inhomogeneous case would stand as a natural generalisation of Theorem \ref{thm:main}, but this goes beyond the scope of this article.

The main difficulty is of course the nature of the domain, which is not regular due to the edges, so that the classical results do not apply directly. Another (classical) difficulty is the non-locality of the Stokes operator, because of the bidimensional (or barotropic) pressure field in the velocity equation. The unusual feature, however, is that the Stokes operator treats the barotropic mode of velocity  (i.e. the vertical average value of the velocity) differently from its baroclinic mode (i.e. the deviation from this average). Following the key idea of \cite{CT_2007}, it is thus natural to decompose the velocity into two contributions: the barotropic one, which is described by a 2D Stokes problem, and the baroclinic one, which solves the stationary heat equation. 

The article is organised as follows: first we introduce the notations needed to define the Stokes operator properly and state our main result. Next we give a proof by splitting the contribution of the Stokes operator into four parts: the barotropic mode of velocity, the associated baroclinic mode, and the two tracers, that is temperature and salinity. The tracers are treated directly using \cite{TZ_2005}, while, for the barotropic mode, we adapt the reasoning of \cite{BS_2025} to our own case. The baroclinic mode is studied by reflection on the flat parts of the boundary, which heuristically ``removes'' the singular edges, so that we can rewrite the problem in the setting of \cite{BA_2025}.

\section{Notations and context}

In the following, we consider a bounded cylindrical tridimensional domain $\mathcal{S} = \mathcal{S}_H \times [-h,0] \subset \R^3$, where $\mathcal{S}_H$ is a smooth bounded and simply connected domain of $\R^2$. This formulation corresponds to a flat bottom assumption, even if we expect the results presented in this paper to be similar for a regular enough non-flat bottom. We adopt the notations:
\begin{align*}
    \nabla[\bcdot] = (\partial_x, \partial_y, \partial_z)^\tr[\bcdot], \quad \Delta&[\bcdot] = \nabla \bcdot (\nabla[\bcdot])\\
    \nabla_H[\bcdot] = (\partial_x, \partial_y)^\tr[\bcdot], \quad \Delta_H[\bcdot] &=\nabla_H \bcdot (\nabla_H[\bcdot])
\end{align*}
We denote by $U = (v,T,S)$ the 4D field representing the system in terms of horizontal velocity, temperature and salinity. Next, the anisotropic diffusion operators $A^v$, $A^T$ and $A^S$ are defined formally as
\begin{align}
    A^{\scriptscriptstyle i} &= -\mu_i (\partial_{xx} + \partial_{yy}) - \nu_i  \partial_{zz}. \label{eq-def-Ai}
\end{align}
with $i \in \{v,T,S\}$, and given viscosities $\mu_i, \nu_i > 0$. We are interested in the following problem,
\begin{equation}
    \begin{pmatrix}
        A^v v\\
        A^T T\\
        A^S S
    \end{pmatrix} + \begin{pmatrix}
        \nabla_H \bar{p}\\
        0\\
        0
    \end{pmatrix} = F, \quad \nabla_H \bcdot \int_{-h}^0 v \: dz'= 0, \label{eq:formal-problem}
\end{equation}
for a given $F = (F_v,F_T,F_S)$, where $\bar{p}$ must be interpreted as a bidimensional (or barotropic) pressure field, that is a Lagrange multiplier associated to the divergence-free condition of \eqref{eq:formal-problem}. Decompose the boundary as $\partial \mathcal{S} = \Gamma_u \cup \Gamma_b \cup \Gamma_l$ -- respectively the upper, bottom and lateral boundaries -- and equip this problem with the boundary conditions of \cite{CT_2007} (other conditions have been suggested, for example \cite{BS_2021,DGHT_2011}),
\begin{align}
    \partial_z v  = 0, && w = 0, && \nu_T\partial_z T + \alpha_T T =0, && \partial_z S=0 && \text{on } \Gamma_u, \label{boundary-conditions}\\
    \partial_z v = 0, && w = 0, && \partial_z T =0, && \partial_z S=0 && \text{on } \Gamma_b, \nonumber \\
    \partial_{\bold{n}_H} v \times \bold{n}_H = 0, && v \bcdot \bold{n}_H = 0, && \partial_{\bold{n}_H} T =0, && \partial_{\bold{n}_H} S =0 && \text{on } \Gamma_l, \nonumber
\end{align}
where $\bold{n}_H$ represents the horizontal component of the vector $\bold{n} = (\bold{n}_H, 0)^\tr$, that is outward normal to the boundary $\Gamma_l$. In addition, $\partial_{\bold{n}_H} v \times \bold{n}_H$ is interpreted as the cross product between $(\partial_{\bold{n}_H} v, 0)^\tr$ and $(\bold{n}_H,0)^\tr$ \cite{CT_2007}. Equivalently, considering the cylindrical direct orthonormal basis $(\bold{n}_H, \bold{t}_H, \bold{z})$, with $\bold{t}_H = \bold{n}_H^\perp$, this condition can be formulated as a ``tangential Neumann boundary'' condition, that is
\begin{equation}
    (\partial_{\bold{n}_H} v) \bcdot \bold{t}_H = 0 \text{ on } \Gamma_l.
\end{equation}
In fact, this condition arises from rewriting the classical free-slip condition on $\Gamma_l$ as follows, \emph{in the flat boundary case},
\begin{equation}
    \left\{
    \begin{array}{l}
        (\nabla \times u) \times \bold{n} = (\nabla \times (v_{\bold{n}_H}, v_{\bold{t}_H}, w)^\tr) \times (1,0,0)^\tr = (\partial_{\bold{n}_H} v_{\bold{t}_H}) \bold{t}_H  + (\partial_{\bold{n}_H} w) \bold{z} = 0,\\
        u \bcdot \bold{n} = v \bcdot \bold{n}_H = v_{\bold{n}_H} = 0.
    \end{array}
    \right.
\end{equation}
Of course, the previous equation also yields an additional boundary condition on $w$, which is disregarded to avoid over-constraining the system. We refer to this condition as \emph{uncurved free-slip}. Notice that the flat boundary condition is formally equivalent to neglecting the curvature contribution, hence its name. We denote by $\kappa$ the curvature of $\partial \mathcal{S}_H$, that is $\partial_{t_H} n_H=\kappa\, t_H$, so that $\kappa\geq 0$ on convex parts of the boundary. In general, the classical free-slip condition on $\Gamma_l$ would yield
\begin{equation}
    \Big((\partial_{\bold{n}_H} v + \kappa v) \bcdot \bold{t}_H\Big) \bold{t}_H  + (\partial_{\bold{n}_H} w) \bold{z} = 0, \label{eq-bound-cond-general}
\end{equation}
which also reads
\begin{equation}
    \partial_{\bold{n}_H} v \times {\bold{n}_H} - \kappa (v\bcdot \bold{t}_H) \bold{z} = 0,
\end{equation}
if we disregard the condition along $\bold{z}$ in \eqref{eq-bound-cond-general}. In turn, it can be interpreted as a ``tangential Robin condition'', where the Robin parameter corresponds exactly to the curvature (with outward normal vector). Although the aim of this article is to cover the setting of \cite{CT_2007} (that is, formally, $\kappa = 0$), no particular difficulty arises from the ``true'' free-slip condition.

\begin{remark}[The boundary conditions of \cite{GMR_2001}]
    The article \cite{GMR_2001} deals only with the velocity components $v$ and $w$. In the flat-bottom case without wind stress, one may rewrite the boundary conditions they treat as, 
    \begin{equation}
        (\partial_z v)\vert_{\Gamma_u} = w\vert_{\Gamma_u} = 0, \quad v\vert_{\Gamma_b} = w\vert_{\Gamma_b} = v\vert_{\Gamma_l} = 0.
    \end{equation}
\end{remark}

\subsection{Function spaces}\label{subsec-def-spaces}

\noindent
In this subsection, we define the Sobolev spaces used below. Remind that the spatial domain is denoted by $\mathcal{S} = \mathcal{S}_H \times [-h,0] \subset \R^3$. We define the following function spaces on $\Omega_S \in \{\mathcal{S}, \mathcal{S}_H\}$, for any real numbers $1 \leq q < \infty$ and $1 \leq p \leq \infty$, and any integers $d \geq 1$ and $m \geq 0$,
\begin{gather*}
    L^q(\Omega_S,\R^d) = \bigg\{u : \Omega_S \rightarrow \R^d \bigg| \int_{\Omega_S} \|u\|^q < +\infty\bigg\},\\
    L^\infty(\Omega_S,\R^d) = \bigg\{u : \Omega_S \rightarrow \R^d \bigg| \esssup_{\Omega_S} \|u\| < +\infty\bigg\},\\
    W^{m,p}(\Omega_S,\R^d) = \bigg\{u \in L^p(\Omega_S,\R^d) \bigg| D^\alpha u \in L^p(\Omega_S, \R^d), |\alpha|\leq m \bigg\}.
\end{gather*}
We write $W^{m,2}(\Omega_S,\R^d) = H^m(\Omega_S,\R^d)$ for any non negative integer $m$. Additionally, we define the spaces $H^s(\Omega_S,\R^d)$ by interpolation, for any positive real number $s$. 

\subsection{Rigid-lid boundary conditions spaces}

\noindent
Let us define the function spaces associated to the rigid-lid boundary conditions \eqref{boundary-conditions}. We define first the following inner products
\begin{gather*}
    (v,v^\sharp)_{H_1} = (v,v^\sharp)_{L^2(\mathcal{S},\R^2)}, \quad (v,v^\sharp)_{V_1} = (v,v^\sharp)_{H_1} + (\nabla v, \nabla v^\sharp)_{L^2(\mathcal{S},\R^{2\times2})}\\
    (T,T^\sharp)_{H_2} = (T,T^\sharp)_{L^2(\mathcal{S},\R)}, \quad (T,T^\sharp)_{V_2} = (T,T^\sharp)_{H_2} + (\nabla T,\nabla T^\sharp)_{L^2} + \frac{\alpha_T}{\nu_T} \int_{\Gamma_u} T T^\sharp,\\
    (S,S^\sharp)_{H_3} = (S,S^\sharp)_{L^2(\mathcal{S},\R)}, \quad (S,S^\sharp)_{V_3} = (S,S^\sharp)_{H_3} + (\nabla S,\nabla S^\sharp)_{L^2(\mathcal{S},\R)}.
\end{gather*}
Then, let
\begin{align}
    (U,U^\sharp)_H = (v,v^\sharp)_{H_1} + (T,T^\sharp)_{H_2} + (S,S^\sharp)_{H_3}, \nonumber\\
    (U,U^\sharp)_V = (v,v^\sharp)_{V_1} + (T,T^\sharp)_{V_2} + (S,S^\sharp)_{V_3},
\end{align}
for $U,U^\sharp \in L^2(\mathcal{S},\R^4)$ and $U,U^\sharp \in H^1(\mathcal{S},\R^4)$, respectively. Also we denote by $\|.\|_H, \|.\|_{H_i}$ and $\|.\|_V,\|.\|_{V_i}$ the associated norms. With a slight abuse of notation, we may write $\|.\|_H, \|.\|_V$ in place of $\|.\|_{H_i}, \|.\|_{V_i}$, respectively. Then, denote by $\mathcal{V}_1$ the space of functions of $C^\infty(\mathcal{S},\R^2)$, such that for all $v \in \mathcal{V}_1$, $\nabla_H \bcdot \int_{-h}^0 v dz = 0$ on $\mathcal{S}_H$ and $v \bcdot \bold{n} = 0$ on $\Gamma_l$. In addition, we define $\mathcal{V}_2 = C^\infty(\mathcal{S},\R)$, and $\mathcal{V}_3$ the space of functions of $C^\infty(\mathcal{S},\R)$ that average to zero over $\mathcal{S}$. Denote by $H_i$ the closure of $\mathcal{V}_i$ for the norm $\|.\|_{H_i}$, and $V_i$ its closure by $\|.\|_{V_i}$. Eventually, define
\begin{equation}
    H=H_1 \times H_2 \times H_3 \text{ and } V=V_1 \times V_2 \times V_3,
\end{equation}
which are also the closures of $\mathcal{V}_1 \times \mathcal{V}_2 \times \mathcal{V}_3$ by $\|.\|_{H}$ and $\|.\|_{V}$, respectively. Often, by abuse of notation, we write $(\bcdot,\bcdot)_H$ instead of $(\bcdot,\bcdot)_{V' \times V}$.


\subsection{The Stokes operator associated to the primitive equation }

We define the barotropic and baroclinic projectors $\mathcal{A}_2 : \R^3 \rightarrow \R^2$, $\mathcal{A} : \R^3 \rightarrow \R^3$ and $\mathcal{R} : \R^3 \rightarrow \R^3$ of the velocity component as follows. For $v \in H$, $h$ being the depth of the ocean, let
\begin{equation}
    \mathcal{A}_2 [v](x,y) = \frac{1}{h} \int_{-h}^0 v(x,y,z') dz', \quad \mathcal{A} [v](x,y,z) = \mathcal{A}_2 [v](x,y), \quad \mathcal{R} [v] = v - \mathcal{A} [v].
\end{equation}
Remark that $\mathcal{A}$ and $\mathcal{R}$ are orthogonal projectors with respect to the inner product $(\bcdot, \bcdot )_{H}$. To simplify notations, we may use $\bar{v}$ in place of $\mathcal{A}_2 [v]$ or $\mathcal{A} [v]$, and $\tilde{v}$ in place of $\mathcal{R} [v]$.

\begin{remark}[Useful algebraic rules on barotropic and baroclinic modes]\hfill\\
    \noindent
    Let $f,g : \mathcal{S} \rightarrow \R$ two scalar functions. Then,
    $$\mathcal{A} (fg) = \bar{f} \bar{g} + \mathcal{A} (\tilde{f} \tilde{g}), \quad \mathcal{R} (fg) = \bar{f} \tilde{g} + \tilde{f} \bar{g} + \mathcal{R} (\tilde{f} \tilde{g}).$$
    In particular, if $\tilde{f}=0$ i.e. $f=\bar{f}$, then
    $$\mathcal{A} (fg) = \bar{f} \bar{g} = f \bar{g}, \quad \mathcal{R} (fg) = \bar{f} \tilde{g} = f \tilde{g},$$
    that is $\mathcal{A}$ and $\mathcal{R}$ commute with the functional $g \mapsto fg$ when $f$ is barotropic. Additionally, for all $i \in \{x,y\}$, we have
    $$\mathcal{A}\partial_i f = \partial_i \mathcal{A} f, \quad \mathcal{R} \partial_i f = \partial_i \mathcal{R} f.$$
    If in addition $f=0$ on $\Gamma_u \cup \Gamma_b$, this is also true for $i=z$.
\end{remark}

\noindent
Then, we define Leray type projectors $\mathbf{P}^v$ and $\mathbf{P}$ as follows (see \cite{BS_2021}),
\begin{equation}
    \mathbf{P}^v v = \mathbf{P}_{2D} \mathcal{A} v + \mathcal{R} v = \mathbf{P}_{2D} \bar{v} + \tilde{v}, \quad \mathbf{P} U = (\mathbf{P}^v v, T, S - S^*)^\tr,
\end{equation}
where $S^*$ denotes the mean value of $S$, and $\mathbf{P}_{2D}$ denotes the 2D Leray projector, subject to the boundary condition $\bar{v} \bcdot \bold{n} =0$ on $\partial \mathcal{S}_H$, which is associated to the barotropic component $\bar{v}$. Notice that the baroclinic component $\tilde{v}$ is left unchanged by the projector $\mathbf{P}^v$, that is $\mathbf{P}$ only affects the barotropic component of the velocity. In addition, $\mathbf{P}$ is the identity over the temperature component, and only removes the average value of the salinity component. Thus, we define the operator $A$ so that, for all $U,U' \in V$, we write $U := (v,T,S)$ and $U' : = (v',T',S')$, and
\begin{multline}
    (AU,U')_H = \mu_v \int_{\mathcal{S}} \nabla_H v : \nabla_H v' + \nu_v \int_{\mathcal{S}} \partial_z v \bcdot \partial_z v' + \mu_T \int_{\mathcal{S}} \nabla_H T \bcdot \nabla_H T'\\
    + \nu_T \int_{\mathcal{S}} \partial_z T \partial_z T' + \alpha_T \int_{\Gamma_u} T T' + \mu_S \int_{\mathcal{S}} \nabla_H S \bcdot \nabla_H S' + \nu_S \int_{\mathcal{S}} \partial_z S \partial_z S'. \label{def-operators}
\end{multline}
Next, we define 
\begin{align}
    \mathcal{D}(A) = \big\{U = (v,T,S)^\tr \in V \big| AU \in H \big\}, \label{eq:definition-D(A)}
\end{align}
thus the operator $A : \mathcal{D}(A) \rightarrow H$ in \eqref{def-operators} is unbounded.

\section{Main result}

From the definitions introduced above, if $U \in \mathcal{D}(A)$,
\begin{equation}
    AU = \mathbf{P} \begin{pmatrix}
        (-\mu_v\Delta_H - \nu_v \partial_{zz}) v\\
        (-\mu_T\Delta_H - \nu_T \partial_{zz}) T\\
        (-\mu_S\Delta_H - \nu_S \partial_{zz}) S
    \end{pmatrix}.
\end{equation}
By integration by parts, there exists a constant $c>0$ such that, for $U \in V$,
\begin{equation}
    (AU + U,U)_H \geq c \|U\|_V^2.
\end{equation}
Therefore, using Lax-Milgram's theorem, it is immediate that, for all $F \in H$, the equation $AU + U = F$ admits a unique solution in $V$. The aim of this article is to prove the following elliptic regularity result,
\begin{theorem}
    The inclusion $\mathcal{D}(A) \subset H^2(\mathcal{S},\R^{4})$ holds, and there exists a constant $C>0$, such that, for all $U \in \mathcal{D}(A)$,
    \begin{equation}
         \|U \|_{H^2(\mathcal{S},\R^{4})}^2 \leq C (\|A U \|_H^2 + \|U\|_H^2).
    \end{equation}
    \label{thm:main}
\end{theorem}

\noindent
\emph{Proof.} We adopt the convention whereby, when we write $C$ on the RHS of an inequality, it refers to a positive constant that is independent of the other members of the inequality. In particular, $C$ does not refer to one single constant, although it is carried out from line to line.

\bigskip

\noindent
For simplicity and without loss of generality, we assume that $\mu_i = \nu_i = 1$ for $i \in \{v,T,S\}$, although it would formally change the parameters $h$ and $\alpha_T$. Let $U := (v,T,S)^\tr \in \mathcal{D}(A)$, so that, by definition, $AU \in H$. We write first that, whenever $U \in H^2(\mathcal{S},\R^{4})$,
\begin{align}
     \|U\|_{H^2(\mathcal{S},\R^{4})}^2 &\leq C(\|\bar{v}\|_{H^2(\mathcal{S}_H,\R^2)}^2 + \|\tilde{v}\|_{H^2(\mathcal{S},\R^2)}^2 + \|T\|_{H^2(\mathcal{S},\R)}^2 + \|S\|_{H^2(\mathcal{S},\R)}^2). \label{eq:elliptic-reg-U}
\end{align}
\emph{Step 1: The tracer components.} Applying \cite[Theorem 4.3]{TZ_2005} and \cite[Theorem 4.1]{TZ_2005} respectively on the $T$ and $S$ components, we have $T,S \in H^2(\mathcal{S},\R)$, and
\begin{gather}
     \|T\|_{H^2(\mathcal{S},\R)}^2 \leq C (\|(-\Delta) T\|_{L^2(\mathcal{S},\R)}^2 + \|T\|_{L^2(\mathcal{S},\R)}^2), \nonumber\\
     \|S\|_{H^2(\mathcal{S},\R)}^2 \leq C (\|(-\Delta) S\|_{L^2(\mathcal{S},\R)}^2 + \|S\|_{L^2(\mathcal{S},\R)}^2). \label{eq:elliptic-reg-S}
\end{gather}

\noindent
\emph{Step 2: The $\bar{v}$-component.} The $\bar{v}$ component is treated by adapting the reasoning of \cite[Section 1.1]{BS_2025}. By testing \eqref{def-operators} with test functions of the form $U' = (\bar{v}',0,0)^\tr$, we infer that the $\bar{v}$ component is solution to the problem,
\begin{equation}
    \bar{v} + (-\Delta_H) \bar{v} + \nabla_H \bar{p} = f, \quad \nabla_H \bcdot \bar{v} = 0, \quad (\bar{v} \bcdot \bold{n}_H)\vert_{\partial \mathcal{S}_H} = \Big((\partial_n \bar{v}) \bcdot \bold{t}_H\Big)\Big\vert_{\partial \mathcal{S}_H} = 0, \label{eq-pbm-v-bar} 
\end{equation}
for $f := \bar{v} + \mathcal{A}_2 (AU)_v \in L^2(\mathcal{S}_H,\R^2)$, where $\bar{p}$ is interpreted as a Lagrange multiplier associated to the divergence-free condition. Consider now the following problem, where $\kappa$ represents the curvature of the boundary $\partial \mathcal{S}_H$,
\begin{equation}
    - \Delta_H \phi + \Delta_H^2 \phi = g, \quad \phi\vert_{\partial \mathcal{S}_H} = (\Delta_H \phi - \kappa \partial_n \phi )\vert_{\partial \mathcal{S}_H} = 0, \label{eq-pbm-phi}
\end{equation}
with $g = - \nabla_H^\perp \bcdot f \in H^{-1}(\mathcal{S}_H,\R)$. The bilinear operator associated to this problem is defined as follows, for $\phi, \psi \in H^1_0(\mathcal{S}_H,\R) \cap H^2(\mathcal{S}_H,\R)$,
\begin{equation}
    a(\phi,\psi) = \int_{\mathcal{S}_H} (\nabla_H \phi \bcdot \nabla_H \psi + \Delta_H \phi \Delta_H \psi) d\mathcal{S}_H - \int_{\partial \mathcal{S}_H} \kappa \partial_n \phi \partial_n \psi \: d(\partial\mathcal{S}_H),
\end{equation}
so that problem \eqref{eq-pbm-phi} is equivalent to finding $\phi \in H^1_0(\mathcal{S}_H,\R) \cap H^2(\mathcal{S}_H,\R)$, such that for all $\psi \in H^1_0(\mathcal{S}_H,\R) \cap H^2(\mathcal{S}_H,\R)$,
\begin{equation}
    a(\phi,\psi) = \langle g, \psi \rangle_{H^{-1}(\mathcal{S}_H,\R) \times H_0^1(\mathcal{S}_H,\R)}. \label{eq:pbm-phi-abstract}
\end{equation}
By \cite[Theorem 3.1.1.1]{Grisvard_2011}, where $(\nabla_H \phi-(\partial_n \phi) n)\vert_{\partial\mathcal{S}_H} = 0$, one has
\begin{equation}
    \|\Delta \phi\|_{L^2}^2 = \|D^2 \phi\|_{L^2}^2 + \int_{\partial \mathcal{S}_H} \kappa |\partial_n \phi|^2 \: d(\partial\mathcal{S}_H).
\end{equation}
This justifies coercivity, and, by Lax-Milgram's theorem, \eqref{eq:pbm-phi-abstract} admits a unique solution $\phi \in H^2(\mathcal{S}_H,\R)$ since $g \in H^{-1}(\mathcal{S}_H,\R)$. Moreover, $\phi$ satisfies
\begin{equation}
    \|\phi\|_{H^2(\mathcal{S}_H,\R)}^2 \leq C (\|g\|_{H^{-1}(\mathcal{S}_H,\R)}^2 + \|\phi\|_{H^1(\mathcal{S}_H,\R)}^2).
\end{equation}

\noindent
\emph{Step 2.1: $H^3$ estimate for $\phi$.} First, we remark that \eqref{eq:pbm-phi-abstract} can be rewritten equivalently, by integration by parts,
\begin{equation}
    \int_{\mathcal{S}_H} (- \phi + \Delta_H \phi) \Delta_H \psi \: d\mathcal{S}_H - \int_{\partial \mathcal{S}_H} \kappa \partial_n \phi \partial_n \psi \: d(\partial\mathcal{S}_H) = \langle g, \psi \rangle_{H^{-1}(\mathcal{S}_H,\R) \times H_0^1(\mathcal{S}_H,\R)}. \label{eq:pbm-phi-abstract-rearranged}
\end{equation}
Next, we consider the following problem,
\begin{equation}
    \Delta_H \Phi = g, \quad \Phi\vert_{\partial \mathcal{S}_H} = \kappa (\partial_n \phi)\vert_{\partial \mathcal{S}_H}. \label{eq:interm-Phi}
\end{equation}
Because $\phi \in H^2(\mathcal{S}_H,\R)$, we have $(\partial_n \phi)\vert_{\partial \mathcal{S}_H} \in H^{1/2}(\partial\mathcal{S}_H,\R)$. By a standard trace theorem, there exists a lifting $l \in H^1(\mathcal{S}_H,\R)$ such that $l\vert_{\partial \mathcal{S}_H} = \kappa (\partial_n \phi)\vert_{\partial \mathcal{S}_H}$. Writing $\Phi' = \Phi - l$, the problem \eqref{eq:interm-Phi} can be reinterpreted as,
\begin{equation}
    \Delta_H \Phi' = g - \Delta_H l, \quad \Phi'\vert_{\partial \mathcal{S}_H} = 0. \label{eq:interm-Phi'} 
\end{equation}
The variational formulation of \eqref{eq:interm-Phi'} is the following: find $\Phi' \in H_0^1(\mathcal{S}_H,\R)$, such that for all $\psi' \in H_0^1(\mathcal{S}_H,\R)$,
\begin{equation}
    \int_{\mathcal{S}_H} \nabla_H \Phi' \bcdot \nabla_H \psi' = - \langle g - \Delta_H l, \psi'\rangle_{H^{-1}(\mathcal{S}_H,\R) \times H_0^1(\mathcal{S}_H,\R)}. \label{eq:pbm-Phi'-abstract}
\end{equation}
We rewrite \eqref{eq:pbm-Phi'-abstract} as follows, by integration by parts, for $\psi' \in H_0^1(\mathcal{S}_H,\R) \cap H^2(\mathcal{S}_H,\R)$,
\begin{equation}
    \int_{\mathcal{S}_H} (\Phi' + l) \Delta_H \psi' - \int_{\partial\mathcal{S}_H} \kappa \partial_n \phi \partial_n \psi'  = \langle g, \psi'\rangle_{H^{-1}(\mathcal{S}_H,\R) \times H_0^1(\mathcal{S}_H,\R)}. \label{eq:pbm-Phi'-abstract-rearranged}
\end{equation}
The problem \eqref{eq:pbm-Phi'-abstract} admits a unique solution $\Phi' \in H_0^1(\mathcal{S}_H,\R)$ by a classical argument, and
\begin{equation}
    \|\Phi'\|_{H^1(\mathcal{S}_H,\R)}^2 \leq C(\|g\|_{H^{-1}(\mathcal{S}_H,\R)}^2 + \|\phi\|_{H^2(\mathcal{S}_H,\R)}^2). \label{eq:bound-Phi'}
\end{equation}
Moreover, subtracting \eqref{eq:pbm-phi-abstract-rearranged} to \eqref{eq:pbm-Phi'-abstract-rearranged}, it follows that $\Phi' = \Delta_H \phi - \phi - l$ by surjectivity of $\Delta_H : H_0^1(\mathcal{S}_H,\R) \cap H^2(\mathcal{S}_H,\R) \rightarrow L^2(\mathcal{S}_H,\R)$. Thus $\Phi = \Delta_H \phi - \phi \in H^1(\mathcal{S}_H,\R)$, and \eqref{eq:bound-Phi'} holds when replacing $\Phi'$ by $\Phi$. Furthermore, $\phi$ is a solution of the following problem
\begin{equation}
    \Delta_H \phi - \phi = \Phi, \quad  \phi\vert_{\partial\mathcal{S}_H} = 0. \label{eq:interm-phi}
\end{equation}
By classical arguments again, $\phi \in H^3(\mathcal{S}_H,\R)$ is the unique solution to \eqref{eq:interm-phi}, and
\begin{equation}
    \|\phi\|_{H^3(\mathcal{S}_H,\R)}^2 \leq C\|\Phi\|_{H^1(\mathcal{S}_H,\R)}^2 \leq C(\|g\|_{H^{-1}(\mathcal{S}_H,\R)}^2 + \|\phi\|_{H^1(\mathcal{S}_H,\R)}^2).
\end{equation}

\noindent
\emph{Step 2.2: The estimate on $\bar{v}$.} 
We denote by $\bar{v}_\phi = \nabla_H^\perp \phi \in H^2(\mathcal{S}_H,\R^2)$, which is divergence-free by construction, and we have the following estimate
\begin{equation}
    \|\bar{v}_\phi\|_{H^2(\mathcal{S}_H,\R^2)}^2 \leq \|\phi\|_{H^3(\mathcal{S}_H,\R)}^2 \leq C (\|f\|_{L^2(\mathcal{S}_H,\R^2)}^2 + \|\bar{v}_\phi\|_{L^2(\mathcal{S}_H,\R^2)}^2).
\end{equation}
Moreover, $\bar{v}_\phi$ is a variational solution of \eqref{eq-pbm-v-bar} since, for each $w \in H^1(\mathcal{S}_H, \R^2)$ such that $w \bcdot \bold{n}_H = 0$ and $\nabla_H \bcdot w = 0$, we write $w = \nabla_H^\perp \psi$ with $\psi \in H_0^1(\mathcal{S}_H,\R) \cap H^2(\mathcal{S}_H,\R)$, and we have by \eqref{eq:pbm-phi-abstract},
\begin{multline}
    (\bar{v}_\phi, w)_{L^2(\mathcal{S}_H,\R^2)} + (\nabla_H \bar{v}_\phi, \nabla_H w)_{L^2(\mathcal{S}_H,\R^{2 \times 2})} = a(\phi,\psi) = \langle g, \psi \rangle_{H^{-1}(\mathcal{S}_H,\R) \times H_0^1(\mathcal{S}_H,\R)}\\
    = (f,w)_{L^2(\mathcal{S}_H,\R^2)}
\end{multline}
Consequently, by uniqueness in $V$, we deduce $\bar{v} = \bar{v}_\phi \in H^2(\mathcal{S}_H,\R^2)$, and
\begin{equation}
     \|\bar{v}\|_{H^2(\mathcal{S}_H,\R^2)}^2 \leq C (\|\mathcal{A}_2 (AU)_v\|_{L^2(\mathcal{S}_H,\R^2)}^2 + \|\bar{v}\|_{L^2(\mathcal{S}_H,\R^2)}^2).\label{eq:elliptic-reg-bar-v}
\end{equation}

\noindent
\emph{Step 3: The $\tilde{v}$-component.}
Let $\mathcal{S}_0 := \mathcal{S}_H \times (-3h/2, h/2)$, and $\mathcal{S}'$ an open smooth bounded domain such that $\mathcal{S} \subset \mathcal{S}_0 \subset \mathcal{S}'$. In addition, decomposing $\partial\mathcal{S}_0 := \Gamma_u^0 \cup \Gamma_b^0 \cup \Gamma_l^0$ with obvious notation, we assume that $\Gamma_l^0 \subset \partial\mathcal{S}'$ and that $\mathcal{S}'$ is symmetric with respect to the plane $\{z=-h/2\}$. Let $\epsilon \in (0, h/4)$, and $\theta \in C^\infty([-3h/2,h/2],[0,1])$, such that $\theta\vert_{[-h-\epsilon,\epsilon]} = 1$, $\theta\vert_{[-3h/2,-5h/4]} = \theta\vert_{[h/4,h/2]} = 0$, and $\theta(-h/2+z) = \theta(-h/2-z)$ for each $z \in [0,h]$. For all $(x,y,z) \in \mathcal{S}'$, we denote by,
\begin{equation}
    u'(x,y,z) = (\theta(z) v^e(x,y,z), 0)^\tr, \label{eq:definition-u'}
\end{equation}
where
\begin{equation}
    v^e(x,y,z) = \left\{ \begin{array}{l}
         \tilde{v}(x,y,z) \text{ if } z \in (-h,0), \\
         \tilde{v}(x,y,-z) \text{ if } z \in (0,h/2),\\
         \tilde{v}(x,y,-2h-z) \text{ if } z \in (-3h/2,-h),\\
         0 \text{ elsewhere.}
    \end{array}\right.
\end{equation}
As such, $u' \in H^1(\mathcal{S}',\R^3)$ since $\tilde{v} \in H^1(\mathcal{S},\R^2)$. 

\noindent
We will prove the following lemma,
\begin{lemma}
    The field $u'$ defined in \eqref{eq:definition-u'} is a variational solution to the following problem defined on $\mathcal{S}'$,  
    \begin{equation}
        (-\Delta) \Psi + \Psi= F', \quad (\Psi \bcdot \bold{n})\vert_{\partial \mathcal{S}'} = \Big((\partial_{\bold{n}} \Psi) \bcdot \bold{t}_i\Big)\Big\vert_{\Gamma_l} = 0, \quad i \in \{1,2\},\label{eq:elliptic-problem-u'}
    \end{equation}
    where $\bold{t}_i$, $i\in\{1,2\}$ is such that $(\bold{n}, \bold{t}_1, \bold{t}_2)$ is a direct orthonormal basis, and for almost every $(x,y,z) \in \mathcal{S'}$,
    \begin{equation}
        F'(x,y,z) = \left\{ \begin{array}{l}
             ((- \Delta + 1)\tilde{v}(x,y,z) , 0)^\tr \text{ if } z \in (-h,0), \\
             ((- \Delta + 1)[\theta(z)\tilde{v}(x,y,-z)] , 0)^\tr \text{ if } z \in (0,h/2),\\
             ((- \Delta + 1)[\theta(z)\tilde{v}(x,y,-2h-z)] , 0)^\tr \text{ if } z \in (-3h/2,-h),\\
             0 \text{ elsewhere.}
        \end{array}\right.   
    \end{equation}
\end{lemma}

\noindent
\emph{Proof.} First of all, we state a useful fact that is used below : notice that, for all $v^\sharp \in \mathbbm{H}^1 := \{\psi \in H^1(\mathcal{S},\R^2) | (\psi \bcdot \bold{n}_H)\vert_{\Gamma_l} = 0\}$,
\begin{equation}
    \int_{\mathcal{S}} \nabla \tilde{v} : \nabla v^\sharp = \int_{\mathcal{S}} \nabla \tilde{v} : \nabla \tilde{v}^\sharp = (\mathcal{R}(AU)_v, \tilde{v}^\sharp )_{L^2(\mathcal{S},\R^2)}, \label{eq:pairing-AUv}
\end{equation}
since $\tilde{v}^\sharp \in V_1$, $\nabla \bar{v}$ is $z$-independent and $\tilde{v}$ averages to zero. In particular, the relation above with $v^\sharp \in C_c^\infty(\mathcal{S},\R^2) \subset \mathbbm{H}^1$ yields $(-\Delta) \tilde{v} = \mathcal{R}(AU)_v$ in the distributional sense, and then 
\begin{equation}
    \Delta \tilde v = \mathcal{R}(AU)_v \in L^2(\mathcal{S},\R^2), \label{eq:equality-lap-tildeV}
\end{equation}
since $AU \in H$. Consequently, we may define the following pairing for any $v^\sharp \in \mathbbm{H}^1$,
\begin{equation}
    \langle \partial_n\tilde v, v^\sharp\rangle := \int_\mathcal{S} \nabla\tilde v : \nabla v^\sharp + \int_\mathcal{S} \Delta \tilde v \cdot v^\sharp = \int_\mathcal{S} \nabla\tilde v : \nabla \bar{v}^\sharp + \int_\mathcal{S} \Delta \tilde v \cdot \bar{v}^\sharp = 0. \label{eq:duality-pairing}
\end{equation}
using \eqref{eq:pairing-AUv} and \eqref{eq:equality-lap-tildeV}. 

\bigskip

\noindent
As is defined, we have $F' \in L^2(\mathcal{S}',\R^3)$, since $\tilde{v} \in H^1(\mathcal{S},\R^2)$, $\Delta \tilde{v} \in L^2(\mathcal{S},\R^2)$ and $\theta \in C^\infty([-3h/2,h/2],[0,1])$. We denote by $H_{u}^1  = \{u^\sharp \in H^1(\mathcal{S}',\R^3) | (u^\sharp \bcdot \bold{n})\vert_{\partial \mathcal{S}'} = 0\}$, so that the variational formulation of \eqref{eq:elliptic-problem-u'} reads: find $\Psi \in H_{u}^1$ such that, for all $u^\sharp := (v^\sharp, w^\sharp)^\tr \in H_{u}^1$,
\begin{equation}
    \int_{\mathcal{S}'} (\nabla \Psi : \nabla u^\sharp + \Psi \bcdot u^\sharp) = \int_{\mathcal{S}'} F' \bcdot u^\sharp. \label{eq:elliptic-problem-u'-abstract}
\end{equation}
We denote by $\mathcal{S}_0^+ = \{(x,y,z) \in \mathcal{S}_0 | z > 0\}$ and $\mathcal{S}_0^- = \{(x,y,z) \in \mathcal{S}_0 | z < -h\}$, and $n^+,n^-$ their respective outward normal vectors. Then, we remark that
\begin{multline}
    \int_{\mathcal{S}'} (\nabla u' : \nabla u^\sharp + u' \bcdot u^\sharp) = \int_{(x,y,z) \in \mathcal{S}} (\nabla \tilde{v} : \nabla v^\sharp + \tilde{v} \bcdot v^\sharp)(x,y,z) \\
    + \int_{(x,y,z) \in \mathcal{S}_0^+} \theta(z) \Big((\nabla_H \tilde{v})(x,y,-z) : (\nabla_H v^\sharp)(x,y,z) + \tilde{v}(x,y,-z) \bcdot v^\sharp(x,y,z)\Big) \\
    + \int_{(x,y,z) \in \mathcal{S}_0^+} \Big(-\theta(z) (\partial_z \tilde{v})(x,y,-z) + \theta'(z) \tilde{v}(x,y,-z)\Big) \bcdot (\partial_z v^\sharp)(x,y,z)\\
    + \int_{(x,y,z) \in \mathcal{S}_0^-} \theta(z) \Big((\nabla_H \tilde{v})(x,y,-2h-z) : (\nabla_H v^\sharp)(x,y,z) + \tilde{v}(x,y,-2h-z) \bcdot v^\sharp(x,y,z)\Big) \\
    + \int_{(x,y,z) \in \mathcal{S}_0^-} \Big(-\theta(z) (\partial_z \tilde{v})(x,y,-2h-z) + \theta'(z) \tilde{v}(x,y,-2h-z)\Big) \bcdot (\partial_z v^\sharp)(x,y,z). \label{eq:elliptic-problem-u'-abstract-LHS}
\end{multline}
Now set $W:=v^\sharp|_S+\tilde t_+\,q_++\tilde t_-\,q_-$, with $\tilde t_+(z) = \theta(-z)$, $q_+(z)=v^\sharp(\cdot,\cdot,-z)$, $\tilde t_-(z)=\theta(-2h-z)$, $q_-(z)=v^\sharp(\cdot,\cdot,-2h-z)$, so that $W\in \mathbbm{H}^1$. Splitting as in \eqref{eq:elliptic-problem-u'-abstract-LHS}, and using the changes of variables $z\mapsto -z$, $z\mapsto -2h-z$, we may compute the contribution on each subdomain $\mathcal{S}$, $\mathcal{S}_0^+$ and $\mathcal{S}_0^-$. Since the contribution of $\mathcal{S}$ is easy to check, we only give the calculation for $\mathcal{S}_0^+$ below, that of $\mathcal{S}_0^-$ being treated similarly.

\bigskip

\newcommand{\Sc}{\mathcal{S}}
\newcommand{\vt}{\tilde v}
\noindent
\emph{Contribution of $\Sc_0^+$.}
Denote by $\tilde{v}_+(x,y,z):=\tilde{v}(x,y,-z)$ for $z\in(0,h/2)$. Then $\vt_+\in H^1(\mathcal{S}_0^+,\R^2)$, $\Delta\vt_+=(\Delta\vt)(\cdot,\cdot,-z)\in L^2(\Sc_0^+,\R^2)$ by \eqref{eq:equality-lap-tildeV}, and $\partial_z\vt_+=-(\partial_z\vt)(\cdot,\cdot,-z)$. Since $\theta$ only depends on $z$, we have in the distributional sense on $\Sc_0^+$,
\[
(-\Delta+1)[\theta\vt_+]=\theta(-\Delta+1)\vt_+-2\theta'\partial_z\vt_+-\theta''\vt_+ .
\]
On the other hand, the $\Sc_0^+$ terms in \eqref{eq:elliptic-problem-u'-abstract-LHS} read
\[
\int_{\Sc_0^+}\theta\big(\nabla_H\vt_+:\nabla_Hv^\sharp+\vt_+\cdot v^\sharp\big)+\int_{\Sc_0^+}\big(\theta\,\partial_z\vt_++\theta'\vt_+\big)\cdot\partial_zv^\sharp .
\]
We write $\theta\,\partial_z\vt_+\cdot\partial_zv^\sharp=\partial_z\vt_+\cdot\partial_z(\theta v^\sharp)-\theta'\,\partial_z\vt_+\cdot v^\sharp$. Furthermore, $\theta'$ is supported in $[\epsilon,h/4]$, that is in the interior of $(0,h/2)$. Hence, an integration by parts in $z$ only gives,
\[
\int_{\Sc_0^+}\theta'\,\vt_+\cdot\partial_zv^\sharp=-\int_{\Sc_0^+}\big(\theta''\vt_++\theta'\partial_z\vt_+\big)\cdot v^\sharp .
\]
Gathering these identities, yields
\begin{equation}
    \int_{\Sc_0^+}(\nabla u':\nabla u^\sharp+u'\cdot u^\sharp)-\int_{\Sc_0^+}F'\cdot u^\sharp
    =\int_{\Sc_0^+}\nabla\vt_+:\nabla(\theta v^\sharp)+\int_{\Sc_0^+}\Delta\vt_+\cdot\theta v^\sharp,
\end{equation}
since the $\theta'$ and $\theta''$ terms cancel out. Now we use the change of variables $z\mapsto-z$. The horizontal derivatives are left unchanged, and we infer the following relations,
\begin{equation*}
    \partial_z\vt_+(x,y,z)=-(\partial_z\vt)(x,y,-z), \quad \partial_z(\theta v^\sharp)(x,y,z)=-\big(\partial_z(\tilde t_+q_+)\big)(x,y,-z),    
\end{equation*}
so that the two signs cancel. Since $\tilde t_+q_+$ vanishes for $z\in(-h,-h/4]$, we reach
\begin{equation}
    \int_{\Sc_0^+}(\nabla u':\nabla u^\sharp+u'\cdot u^\sharp)-\int_{\Sc_0^+}F'\cdot u^\sharp
    =\int_{\Sc}\nabla\vt:\nabla(\tilde t_+q_+)+\int_{\Sc}\Delta\vt\cdot\tilde t_+q_+ .
\end{equation}

\noindent
Summing the contributions of each subdomain $\mathcal{S}$, $\mathcal{S}_0^+$ and $\mathcal{S}_0^-$, one obtains
\begin{equation}
    \int_{\mathcal{S}'}(\nabla u':\nabla u^\sharp+u'\cdot u^\sharp)-\int_{\mathcal{S}'}F'\cdot u^\sharp =\int_{\mathcal{S}}\nabla\tilde v:\nabla W+\int_{\mathcal{S}}\Delta\tilde v\cdot W=\langle\partial_n\tilde v,W\rangle=0. \label{eq:elliptic-problem-u'-abstract-F'terms}
\end{equation}
Hence $u'$ solves \eqref{eq:elliptic-problem-u'-abstract}, and therefore is a variational solution of \eqref{eq:elliptic-problem-u'}.

\CQFD

\noindent
Thus, using the polarised version of \cite[Theorem 3.1.1.2]{Grisvard_2011}, we obtain, for all $\phi \in H_u^1$,
\begin{equation}
    \int_{\mathcal{S}} \nabla u' : \nabla \phi = \int_{\mathcal{S}} (\nabla \times u') \bcdot (\nabla \times \phi) + (\nabla \bcdot u') (\nabla \bcdot \phi) - \int_{\Gamma_l} \kappa (u' \bcdot \bold{t}_H) (\phi \bcdot \bold{t}_H),
\end{equation}
and integrating by parts $-\Delta u' = -\nabla \times \nabla \times u' - \nabla (\nabla \bcdot u')$, we can rewrite \eqref{eq:elliptic-problem-u'} in the form of the problem covered by \cite{BA_2025} (that is their variational formulations are identical),
\begin{equation}
    -\Delta u'' + u'' = F',\qquad u''\bcdot n=0,\qquad (\nabla\times u'')\times n=b\times n\ \text{ on }\partial S'. \label{eq-pbm-u''}
\end{equation}
with $b := \kappa(u' \bcdot t_H) e_z$ on $\Gamma_l^0$ and $b := 0$ elsewhere, which is well-defined because $u' \in H^1(\mathcal{S}',\R^3)$. By \cite[Theorem 2.1]{BA_2025}, the problem \eqref{eq-pbm-u''} admits a unique solution $u''= u' \in H^2(\mathcal{S}',\R^3)$, and
\begin{equation}
    \|u'\|_{H^2(\mathcal{S}',\R^3)}^2 \leq C (\|F'\|_{L^2(\mathcal{S}',\R^3)}^2 + \|u'\|_{H^1(\mathcal{S}',\R^3)}^2).
\end{equation}    
Therefore, denoting by $v'$ the horizontal component of $u'$ again,
\begin{equation}
    \|(v')\vert_{\mathcal{S}}\|_{H^2(\mathcal{S},\R^2)}^2 \leq C \|u'\|_{H^2(\mathcal{S}',\R^3)}^2 \\
    \leq C (\|(-\Delta) \tilde{v}\|_{L^2(\mathcal{S},\R^2)}^2 + \|\tilde{v}\|_{H^1(\mathcal{S},\R^2)}^2). \label{eq:elliptic-reg-interm}
\end{equation}
Hence, $\tilde{v} = (v')\vert_{\mathcal{S}} \in H^2(\mathcal{S},\R^2)$, and since
\begin{equation}
    \|\tilde{v}\|_{H^1(\mathcal{S},\R^2)}^2 \leq  C (\|(-\Delta) \tilde{v}\|_{L^2(\mathcal{S},\R^2)}^2 + \|\tilde{v}\|_{L^2(\mathcal{S},\R^2)}^2),
\end{equation}
we have,
\begin{equation}
    \|\tilde{v}\|_{H^2(\mathcal{S},\R^2)}^2 \leq C (\|(-\Delta) \tilde{v}\|_{L^2(\mathcal{S},\R^2)}^2 + \|\tilde{v}\|_{L^2(\mathcal{S},\R^2)}^2). \label{eq:elliptic-reg-tilde-v}
\end{equation}
\emph{Step 4: The estimate on $U$.} From the steps above, we infer that $U \in H^2(\mathcal{S},\R^4)$. Furthermore, gathering \eqref{eq:elliptic-reg-S}, \eqref{eq:elliptic-reg-bar-v} and \eqref{eq:elliptic-reg-tilde-v} into \eqref{eq:elliptic-reg-U} finally yields,
\begin{align}
     \|U\|_{H^2(\mathcal{S},\R^{4})}^2 \leq C (\|AU\|_{L^2(\mathcal{S},\R^4)}^2 + \|U\|_{L^2(\mathcal{S},\R^4)}^2). \label{eq:elliptic-ref-final-arg}
\end{align}
\CQFD

\noindent
\textbf{Funding.} The author acknowledges the support of the ERC EU project 856408-STUOD.

\noindent
\textbf{Use of AI.} The author declares that Claude Sonnet 5 has been used, over several independent sessions, for copy-editing, spell check, proof verification, and for discussing proof strategies: given an independently written working version of this article, it suggested arguments for Step 2 and Lemma 3.2, as well as general insights and some bibliographic references. All arguments were systematically verified, rewritten and corrected when necessary by the author, who takes full responsibility for the scientific integrity of this work.

\noindent
\textbf{Competing interests.} The author declares having no competing interest.

\bibliographystyle{sn-custom}
\bibliography{sn-bibliography}

\end{document}